\documentclass[a4paper,11pt]{article}
\usepackage[left=2.5cm,right=2.5cm,top=2.5cm,bottom=2.5cm,marginparwidth=17.5mm]{geometry}
\usepackage[english]{babel}
\usepackage{authblk}
\usepackage{amssymb,amsmath,amsthm}
\usepackage{bbm}
\usepackage{graphicx,subcaption,csquotes}
\usepackage[hidelinks]{hyperref}
\usepackage{doi}
\usepackage{cleveref}
\usepackage[style=numeric, backend=biber, giveninits=true,doi=true,isbn=false,url=false,eprint=false, date=year, sorting=none]{biblatex}
\usepackage{tikz,pgfplots}
\pgfplotsset{compat=1.15}
\usepackage{mathrsfs}
\usepackage[shortlabels]{enumitem}
\usetikzlibrary{arrows}

\usepackage{color}
\usepackage{sidenotes}

\definecolor{nameCol}{rgb}{0.2,0.2,0.3}

\definecolor{nameCol2}{rgb}{0.6,0.6,0.9}

\newcommand{\divdif}{\mathord{\kern.43em{\vrule width.6pt height6pt depth-.28pt} \kern-.41em\Delta}}

\newcommand{\email}[1]{\protect\href{mailto:#1}{#1}}

\newcommand{\ev}[1]{\mathbb{E} \left[#1\right] }
\newcommand{\cev}[2]{\mathbb{E} \left[ \left.#1  \right\vert #2\right] }

\DeclareMathOperator{\Cov}{Cov}
\DeclareMathOperator{\var}{var}

\newcommand{\Pd}{\mathcal{P}_d}

\newcommand{\PX}{\mathbb{P}_{\vX}}
\newcommand{\PY}{\mathbb{P}_{Y}}

\newcommand{\spA}{{\mathcal A}}

\newcommand{\spU}{{\mathcal U}}

\newcommand{\spX}{{\mathcal X}}
\newcommand{\spY}{{\mathcal Y}}

\newcommand{\vnull}{\boldsymbol 0}

\newcommand{\vu}{\boldsymbol u}

\newcommand{\vx}{\boldsymbol x}

\newcommand{\vU}{\boldsymbol U}

\newcommand{\vX}{\boldsymbol X}

\newcommand{\vZ}{\boldsymbol Z}

\newcommand{\valpha}{{\boldsymbol \alpha}}

\newcommand{\R}{\mathbb{R}}

\newcommand{\Prob}{\mathbb{P}}

 \newtheorem{thm}{Theorem}
 
 \newtheorem{cor}[thm]{Corollary}
 \newtheorem{prop}[thm]{Proposition}
 
 \newtheorem{rem}[thm]{Remark}
 
 \newtheorem{ass}[thm]{Assumption}
 
 \numberwithin{thm}{section}
  \numberwithin{equation}{section}

\definecolor{blue2}{RGB}{0,0,153}
\definecolor{blue1}{RGB}{0,0,255}
\definecolor{firebrick}{RGB}{178,34,34}          

\definecolor{stressCol}{rgb}{1.0,0.1,0.1}

\title{Mathematical analysis of variance-based reliability sensitivity indices for affine linear limit-state functions}	
\author{Elisabeth Ullmann\thanks{Department of Mathematics, TUM School of Computation, Information and Technology, Technical University of Munich, Germany (\email{elisabeth.ullmann@tum.de})}}

\begin{document}
	
\maketitle
		
\begin{abstract}
In this work we analyze the sensitivity of indicator random variables associated with a failure event that occurs with a small probability.
This is a classical problem in engineering risk and reliability analysis.
For the sensitivity analysis we use the well-known Sobol' indices defined in terms of the variance decomposition of the failure indicator random variable.
We derive tight two-sided bounds for the closed and total Sobol' indices of affine linear limit-state functions and standard Gaussian inputs.
In addition we show that the closed and total Sobol' indices approach either zero or one in the limit of the failure probability going to zero.
This proves rigorously an empirical observation in previous studies.
Moreover, we show that the relative variance decomposition of the failure indicator random variable collapses to a single term, which involves the interactions of all random variables present in the limit-state function, in the limit of a vanishing failure probability.
We illustrate the theoretical results by a simple test problem with an affine linear limit-state function.
Moreover, we consider a practical engineering test problem with a nonlinear limit-state function.
\end{abstract}

\section{Introduction}

In this work we are concerned with the sensitivity analysis (SA) of a mathematical model with respect to variations of the model inputs.
This is a classical problem in Computational Science and Engineering.
We assume that the model inputs are realizations of a random vector $\vX=(X_1,\dots,X_d)^\top$, $d \in \mathbb{N}$, with statistically independent components. 
The random model output is the real-valued random variable $g(\vX)$, where $g\colon \mathbb{R}^d \rightarrow \mathbb{R}$ is a deterministic function.
This setting is called \textit{statistical SA} or \textit{global SA} \cite{Saltelli_primer, SA_book} and is an important branch of Uncertainty Quantification (UQ) \cite{handbook_UQ}.

In Engineering Risk and Reliability Analysis one is interested in the sensitivity of the \textit{probability of failure} $P_F$, where the failure event is associated with the random model output $g(\vX)$.
This special case of SA is called reliability-based SA. 
We follow the literature and study the sensitivity of $P_F$ with respect to the fluctuations in $\vX$ by using the Sobol--Hoeffding or variance decomposition \cite{SA_book, Hoeffding:1948, Sobol:1993} of  $\mathbbm{1}_F(\vX)$, the indicator random variable of the failure domain. 
The resulting Sobol' indices are called \textit{variance-based importance measure} \cite{Li:2012}, \textit{global reliability sensitivity indices}, \cite{Wei:2012}, \textit{reliability-oriented Sobol' indices} \cite{Perrin:2019}, or \textit{variance-based reliability sensitivity indices} \cite{Papaioannou:2021}.
We follow this convention, however, we note that the term \textit{variance-based} does not describe the full picture. 
Indeed, if the random vector $\vX$ follows the standard Gaussian distribution, then the Sobol' indices of $\mathbbm{1}_F(\vX)$ can be expressed in terms of the Pearson $\chi^2$-divergence of suitable marginal densities \cite{He:2020, Ling:2019, Perrin:2019, Wang:2018, Wang:2019, Xiao:2017, Yun:2018}.
Hence the variance-based Sobol' indices include information that goes beyond the second central moment of the input distribution.
Sensitivity indices with this property are often called \textit{moment-independent} sensitivities \cite{SA_book}. 
The moment-independent aspect of the reliability sensitivity indices was already pointed out by Li et al. \cite{Li:2012}.  

The definition of sensitivity indices based on the failure indicator random variable $\mathbbm{1}_F(\vX)$ is only one of many options in reliability-based SA. 
Note that $P_F$ is a deterministic quantity in our setting.
To be able to apply the tools of statistical SA we must study a random variable.
Looking at the failure indicator random variable is perhaps an obvious choice.
However, it is not hard to see that Sobol' indices associated with $\mathbbm{1}_F(\vX)$ describe the sensitivity of the crude Monte Carlo estimator for $P_F$.
Whether this gives any information on the sensitivity of $P_F$ itself is not always clear.
Moreover, as we prove in this work, for affine linear functions $g$ and a standard Gaussian input vector $\vX$, the variance-based reliability sensitivity indices approach zero or one, respectively, in the limit $P_F \rightarrow 0$.
This property has been observed empirically in previous studies \cite{Papaioannou:2021, Perrin:2019} and limits the usefulness of the variance-based reliability sensitivity indices.

There are many alternatives to variance-based reliability sensitivities, for example, the support indices by Fruth et al. \cite{Fruth:2019}, gradient-based indices by Dupuis et al. \cite{Dupuis:2020} and extremum Sobol' indices by Wong et al. \cite{Wong:2021}.
Marrel and Chabridon \cite{Marrel:2021} propose regional SA or target SA, which refers to studying critical events in or near the failure domain, and define associated sensitivity indices.
It is also possible to consider the sensitivity of the probability of failure with respect to deterministic design parameters, see e.g. the works \cite{Dubourg2014, Papaioannou2018, Andrade2025, Au2026}.
Finally, variance-based reliability sensitivity indices for statistically dependent random inputs are studied in \cite{Ehre2024}.

Having chosen a suitable sensitivity index, the next task is to evaluate the index.
As a general idea we can approximate the function $g$ by first- or second-order reliability methods (FORM/SORM) \cite{Rackwitz1978, FORM-SORM}.
The exact sensitivity indices are then approximated using the FORM/SORM-based truncated Taylor expansion anchored at a design point, see e.g. the works \cite{Papaioannou:2021, Papaioannou2025} for FORM-based approximations.
Other approximations are based on surrogate models for $g$.
For example, Perrin and Default \cite{Perrin:2019} discuss some reliability-oriented sensitivity indices and their efficient evaluation by surrogate models.
In general, reliability-based Sobol' indices must be estimated by sampling-based techniques.
The crude Monte Carlo estimator of Sobol' indices is an expensive double-loop estimator because sensitivity indices are defined in terms of variances of conditional expectations.
Cheaper estimators avoid the double-loop by pick-freeze approaches \cite{gamboa_pickFreeze, janon2014asymptotic_of_aggr_and_scal_PickFreeze} or rank statistics estimators \cite{Gamboa2022}.
Multilevel estimators for sensitivity indices \cite{Qian2018} can also reduce the computational cost.
In the context of reliability sensitivity analysis Li et al. \cite{Li2019} propose an efficient method using failure samples. 

We follow a different, \textit{sampling-free} approach and develop mathematical bounds for variance-based reliability sensitivity indices.
Ideally, these bounds are two-sided and tight, can be computed with low cost, and preserve the ranking of the random inputs.
Then we can replace the estimators for Sobol' indices by the associated bounds.
In addition, the mathematical bounds can provide insights into the asymptotic behavior of the sensitivity indices as the failure probability $P_F \rightarrow 0$.
We achieve these goals for affine linear functions $g$ and standard normal input random vector $\vX$, building upon the analytical expressions derived by Papaioannou and Straub \cite{Papaioannou:2021} and the bounds for the bivariate normal copula by Meyer \cite{Meyer:2009, Meyer:2013}.
Our bounds are inexpensive to compute and require only the FORM $\alpha$-factors which are routinely computed in reliability problems.
We remark that Roustant et al. \cite{Roustant2017, Roustant2020} develop upper and lower bounds for sensitivity indices in terms of derivative-based sensitivity measures.
In our setting we cannot build directly on these ideas since the indicator function of the failure domain is not differentiable.

\paragraph{Organization.}
This article is structured as follows. 
We recall the concept of variance-based reliability sensitivity indices in \Cref{sec:relSI}.
In particular, we develop an expression of the closed sensitivity index in terms of the bivariate normal copula in \Cref{sec:copula:relSI}.
In \Cref{sec:bounds} we prove tight two-sided bounds for the sensitivity indices and affine linear limit-state functions in standard normal space.
Moreover, we discuss the ranking of the random inputs.
\Cref{sec:asymptotics} analyzes the sensitivity indices in the limit of a vanishing failure probability.
In \Cref{sec:exa} we present numerical illustrations of the theory, and \Cref{sec:conclusion} has concluding remarks.

\paragraph{Notation.}
For a positive integer $d$, let $1:d$ denote the set $\{1,2,\dots,d\}$.
Let $\Pd$ denote the set of all subsets of $1:d$.
For a subset $A\in \Pd$, let $A^c$ denote the set $1:d\backslash A$.
For an integer $j \in 1:d$, we use $j$ to represent the set $\{j\}$ whenever the context is clear.
Moreover, let $-j$ denote the set $1:d\backslash \{j\}$.
Let $|A|$ denote the cardinality of $A$. 
For $\vx \in \mathbb{R}^d$, let $\vx_A$ denote the $|A|$-dimensional vector containing only the elements $x_j$, where $j \in A$. 
For $A=\emptyset$ we define $\vx_\emptyset:=\vnull$.
For the random vector $\vX$ taking values in $\mathbb{R}^d$, let $\vX_A$ denote the random vector containing only the components $X_j$, where $j \in A$.
For $A=\emptyset$ we define $\vX_\emptyset:=0$.
The empty set $\emptyset$ is denoted by $0$ whenever the context is clear.
The Euclidean vector norm is denoted by $\Vert \cdot \Vert$.
The univariate standard normal probability density function (pdf) is $\varphi\colon \mathbb{R}\rightarrow \mathbb{R}$, the univariate standard normal cumulative distribution function (cdf) is $\Phi\colon \mathbb{R}\rightarrow \mathbb{R}$, the $d$-variate standard normal pdf is $\varphi_d\colon \mathbb{R}^d \rightarrow \mathbb{R}$, and the $d$-variate stanard normal cdf is $\Phi_d \colon \mathbb{R}^d \rightarrow \mathbb{R}$, where $d \geq 1$.
Finally, for $a,b \in \mathbb{R}^+$ we write $a \lesssim b$ if $a/b$ is bounded independently of the probability of failure $P_F$.
Analogously, we write $a \gtrsim b$ if $b/a$ is bounded independently of $P_F$, and $a\sim b$ if $a \lesssim b$ and $a \gtrsim b$ holds.

\section{Variance-based reliability sensitivity indices}\label{sec:relSI}
We recall the definition of the reliability sensitivity indices in \Cref{sec:def:relSI}, formulate the assumptions for the analysis in \Cref{sec:ass} and express some indices in terms of the bivariate normal copula in \Cref{sec:copula:relSI}.

We work in the following setting. 
Let $\vx=(x_1,x_2,\dots,x_d)^\top \in \spX \subseteq \mathbb{R}^d$, $d \in \mathbb{N}$, denote the input vector and $y \in \spY \subseteq \mathbb{R}$ the output of a given process model. 
The input-output relationship is expressed by the map $g\colon \spX \rightarrow \spY$, and we write $y=g(\vx)$. 
In Uncertainty Quantification (UQ) the input vector $\vx$ is modelled as realization of a random vector $\vX\colon \Omega \rightarrow \spX$ defined on a suitable probability space $(\Omega, \spA, \Prob)$.
The induced probability measure on $(\spX, \mathcal{B}(\spX))$ is denoted by $\PX$.  
If the map $g$ is sufficiently smooth, then the output $y=g(\vx)$ is a realization of a real-valued random variable $Y\colon \Omega \rightarrow \mathbb{R}$ with probability measure $\PY$ on $(\spY, \mathcal{B}(\spY))$.
Our task is now to determine the probability of an event that is highly unlikely.
Mathematically, the event of interest is expressed with the input-output map $g$.
The associated probability is
\begin{equation}\label{eq:PF}
	P_F
	:=
	\mathbb{P}(g(\vX)< 0)
	=
	\int_{\spX} \mathbbm{1}_{\{g< 0\}}(\vx)\mathrm{d}\PX(\vx).
\end{equation}
In Engineering Risk Analysis the map $g$ is called \textit{limit-state} function (LSF) since the zero-level set of $g$ divides the input space into the \textit{safe domain} $D_S:=\{\vx \in \spX\colon g(\vx)>0\}$, the \textit{failure domain}  $D_F:=\{\vx \in \spX\colon g(\vx)< 0\}$ and the \textit{limit-state surface} $D_0:=\{\vx \in \spX\colon g(\vx)= 0\}$. 
The probability $P_F$ in \eqref{eq:PF} is called \textit{probability of failure}.
We are interested in the case $P_F\ll 1$.

\subsection{Definition of the indices}\label{sec:def:relSI}

In the following we use the terms \textit{variance-based reliability sensitivity index} and \textit{reliability-oriented Sobol' index} interchangably.
Moreover, we will drop the terms \textit{reliability-oriented} or \textit{reliability sensitivity} whenever the context is clear.
Let 
\[
\mathbbm{1}_{F}(\vx)
:=
\begin{cases}
1, & \quad \vx \in D_F,\\
0, & \quad \vx \notin D_F, 
\end{cases}
\] 
be the indicator function of the failure domain.
Define the Bernoulli random variable $Z:=\mathbbm{1}_F(\vX)$ with success probability $1-P_F$ and failure probability $P_F$.
It holds $\ev{Z}=P_F$ and $\var Z = \ev{Z^2}-\ev{Z}^2=P_F-P_F^2 <\infty$, thus $Z \in L^2(\PX)$.
Under our assumptions the indicator random variable admits the Sobol'--Hoeffding decomposition \cite{SA_book, Hoeffding:1948, Sobol:1993}
\begin{equation}\label{shdecomp}
\mathbbm{1}_F(\vX)
=
\sum_{A \in \mathcal{P}_d} \mathbbm{1}_{F,A}(\vX_A), \quad \PX-a.s.,
\end{equation}
where the terms in the sum above satisfy certain orthogonality conditions.
In particular, we can decompose the variance of $Z$ as \cite[p.52]{SA_book}
\begin{equation}\label{vardecomp}
\var \mathbbm{1}_F(\vX)
=
\sum_{A \in \mathcal{P}_d, A \neq \emptyset}\var \mathbbm{1}_{F,A}(\vX_A).
\end{equation}
The variance decomposition in \eqref{vardecomp} is the key ingredient for the definition of various types of reliability-oriented Sobol' indices.
The variance-based reliability sensitivity index is defined as
\begin{equation}\label{SA}
S_A:= \frac{V_A}{V}, \quad A \in  \Pd,\, A \neq \emptyset,
\end{equation}
where $V_A :=\var \mathbbm{1}_{F,A}(\vX_A)$ and $V:= \var\mathbbm{1}_{F}(\vX)$.
For $A=\emptyset$ we define $S_\emptyset:=0$.
The index $S_j=S_{\{j\}}$, $j \in 1\colon d$, associated with the singleton $\{j\}$ is called main effect sensitivity index.
The closed sensitivity index associated with $A \in \Pd$ is defined as
\begin{equation}\label{closedSI}
S_A^\text{clos}
:=
\sum_{B \in \Pd, B \subseteq A} S_{B}.
\end{equation}
In words, $S_A^{clos}$ is the fraction of the variance of the failure indicator random variable which can be attributed to the random inputs in $\vX_A$ alone, including interactions of the components of $\vX_A$.
The total effect sensitivity index associated with $A \in \Pd$ is defined as
\begin{equation}\label{totalSI}
	S^t_A
	:=
	\sum_{B \in \mathcal{P}_d, B \cap A \neq \emptyset} S_{B}.
\end{equation}
In words, $S^t_A$ is the fraction of the variance of the failure indicator random variable which can be attributed to the random inputs in $\vX_A$, including interactions with the random variables not  in $\vX_{A}$. 
Importantly, from the proof of the variance decomposition in \eqref{vardecomp}, see e.g. \cite[p.52]{SA_book}, it follows that
the closed sensitivity index can be written in terms of the variance of a conditional expectation,
\begin{equation}\label{SAclos}
	S_A^{\text{clos}}
	=
	\var
 \cev{\mathbbm{1}_F(\vX)}{\vX_A}/V.
 \end{equation}
Moreover, by construction the sensitivity indices sum to one.
For a fixed index set $A \in \Pd$ this gives
\[
	\begin{split}
			1
			=
			\sum_{B \in \Pd} S_B
			&=
			\sum_{B \in \Pd, B \cap A \neq \emptyset } {S_{B}}+ \sum_{B \in \Pd, B \cap A = \emptyset } {S_{B}}
			=
			S_A^t+ \sum_{B \in \Pd, B \subseteq A^c } S_A
			=
			S_A^t+S_{A^c}^\text{clos}.
	\end{split}
\]
Thus, the total effect sensitivity index can be expressed in terms of the closed effect of the complement set $A^c$,
\begin{equation}\label{SAtot}
	S_A^{t}
	=
	1-S_{A^c}^{clos}.
\end{equation}

\subsection{Assumptions for the analysis}\label{sec:ass}

While the reliability sensitivity indices are defined for general random input vectors $\vX$, we work in the standard normal space in the remaining part of this manuscript.
That is, we apply a transformation $\vU=T(\vX)$, where $T\colon \R^d \rightarrow \R^d$ is a deterministic, invertible map and $\vU \sim N(\vnull,I_d)$ is a standard normal random vector.
This assumption is convenient and typical in reliability analysis.
For example, if the random input vector $\vX$ has statistically independent components $X_i$, $i=1,\dots,d$, where each $X_i$ has a continuous, strictly increasing cumulative distribution function (cdf) $F_{X_i}$, then the transformation is given by
\[
U_i
=
T_i(X_i)
=
\Phi^{-1}(F_{X_i}(X_i)), \quad i=1,\dots,d.
\]
The LSF $g$ is then replaced by the function $G(\vu):=g(T^{-1}(\vu))$, and the failure probability is written as
\begin{equation}\label{eq:PF-Uspace}
	P_F
	=
	\mathbb{P}(G(\vU)< 0)
	=
	\int_{\spU} \mathbbm{1}_{\{G< 0\}}(\vU)\varphi_d(\vu)\mathrm{d}\vu,
\end{equation}
where $\spU=\R^d$, the image space of the standard normal random vector $\vU$, and $\varphi_d$ denotes the standard normal probability density function (pdf). Hence, from now on, we make the following assumption on the random input vector. 

\begin{ass}\label{ass:snsp}
	The input random vector $\vU$ follows the $d$-variate standard normal distribution; notation: $\vU \sim N(0,I_d)$.
	In particular, the components $U_j$, $j=1,\dots,d$ are \textit{statistically independent}.
\end{ass}	

In addition, our analysis focuses on \textit{affine linear} limit-state functions.

\begin{ass}\label{afflin}
	The LSF $G(\vu)=\beta-\valpha^\top \vu$, $\valpha, \vu \in \mathbb{R}^d$, $\Vert \valpha \Vert=1$, $\beta \in \mathbb{R}$.
\end{ass}

\subsection{Expressing the closed sensitivity index in terms of the bivariate normal copula}\label{sec:copula:relSI}

Under the assumptions in \Cref{sec:ass} we now express the closed sensitivity index in terms of the bivariate normal copula.
This expression is crucial for bounding the sensitivity indices in \Cref{sec:bounds} and for the asymptotic analysis in \Cref{sec:asymptotics}.
We begin by recalling the definition of the cdf and pdf of the bivariate normal distribution, and the definition of the bivariate normal copula.

	The bivariate normal distribution with correlation parameter $\rho \in (-1,1)$ has the pdf
	\begin{equation}\label{phi2}
		\varphi_2(u_1,u_2;\rho)
		:=
		\frac{1}{2\pi \sqrt{1-\rho^2}} \exp\left(-\frac{u_1^2-2\rho u_1u_2+u_2^2}{2(1-\rho^2)}\right), \quad (u_1,u_2) \in \mathbb{R}^2,
	\end{equation}
	and the cdf
	\begin{equation}\label{Phi2}
		\Phi_2(t_1,t_2;\rho)
		:=
		\int_{-\infty}^{t_1} \int_{-\infty}^{t_2} \varphi_2(u_1,u_2;\rho)\mathrm{d}(u_1,u_2), \quad (t_1,t_2) \in \mathbb{R}^2.
	\end{equation}
	The bivariate normal copula $C$ with correlation parameter $\rho \in (-1,1)$ is defined as
	\begin{equation}\label{copula}
		C(s_1,s_2;\rho):=\Phi_2(\Phi^{-1}(s_1), \Phi^{-1}(s_2);\rho), \quad (s_1,s_2) \in [0,1]^2.
	\end{equation}
Now we state an important result: We express the closed reliability index as function of the failure probability $P_F$ by using the bivariate normal copula.
\begin{prop}
	Consider an affine linear limit-state function of the form $G(\vu)=\beta-\valpha^\top \vu$, $\valpha, \vu \in \mathbb{R}^d$, $\Vert \valpha \Vert=1$, $\beta \in \mathbb{R}$.
	Then it holds
	\begin{equation}\label{mySAclos}
		S_A^\text{clos}(P_F)
		= 
		\frac{C(P_F,P_F;\Vert \valpha_A \Vert^2)-P_F^2}{P_F(1-P_F)}, \qquad A \in \Pd,
	\end{equation}
	where $C$ is the bivariate normal copula in \eqref{copula}.
\end{prop}
\begin{proof}
	Our starting point is the proof of \cite[Prop.~4.1]{Papaioannou:2021}.
	Recall that it holds
	\[
	S_A^\text{clos}
	=
	\frac{\var \cev{\mathbbm{1}_{F}(\vU)}{\vU_A}}{\var \mathbbm{1}_F(\vU)}
	=
	\frac{\ev{\cev{\mathbbm{1}_{F}(\vU)}{\vU_A}^2}-(\ev{\cev{\mathbbm{1}_F(\vU)}{\vU_A}})^2}{P_F(1-P_F)}
	=
	\frac{\ev{\cev{\mathbbm{1}_{F}(\vU)}{\vU_A}^2}-P_F^2}{P_F(1-P_F)}.
	\] 
	In \cite[eq.(30)]{Papaioannou:2021} it is then argued that 
	\[
	\begin{split}
		\ev{\cev{\mathbbm{1}_{F}(\vU)}{\vU_A}^2}
		&=
		\int_{\mathcal{U}_A} \Phi\left(\frac{\valpha_A^\top \vu_A-\beta}{\sqrt{1-\Vert \valpha_A\Vert^2}}\right)^2 \varphi_{|A|}(\vu_A)\mathrm{d}\vu_A\\
		&=
		\mathbb{P}(\sqrt{1-\Vert \valpha_A\Vert^2}\widetilde U_1-\valpha_A^\top \vU_A \leq -\beta,\sqrt{1-\Vert \valpha_A\Vert^2}\widetilde U_2-\valpha_A^\top \vU_A \leq -\beta),
	\end{split}
	\]
	where $\widetilde U_1$, $\widetilde U_2$ are independent standard normal random variables.
	Define the random vector $\vZ=(Z_1, Z_2)^\top$ with components $Z_i:=\sqrt{1-\Vert \valpha_A\Vert^2}\widetilde U_i-\valpha_A^\top \vU_A$, $i=1,2$.
	$\vZ$ follows the bivariate normal distribution, where $\ev{Z_i}=0$ and $\ev{Z_i^2}=1$.
	Crucially, the components $Z_1, Z_2$ are correlated with correlation coefficient
	\[
	\Cov(Z_1,Z_2)
	=
	\ev{Z_1 Z_2}
	=
	0-2 \sqrt{1-\Vert \valpha_A\Vert^2} \cdot 0 + \Vert \valpha_A\Vert^2
	=
	\Vert \valpha_A \Vert^2.
	\]
	Finally, together with $P_F=\Phi(-\beta)$, or, equivalently, $-\beta = \Phi^{-1}(P_F)$, we obtain
	\[
	\begin{split}
		\ev{\cev{\mathbbm{1}_{F}(\vU)}{\vU_A}^2}
		&=
		\mathbb{P}(Z_1\leq-\beta, Z_2 \leq -\beta)
		=
		\Phi_2(-\beta,-\beta;\Vert \valpha_A \Vert^2)
		=
		C(P_F, P_F; \Vert \valpha_A \Vert^2)
	\end{split}
	\]
	from which the claim in \eqref{mySAclos} follows.
	
\end{proof}

\begin{rem}
\cite[Prop.~4.1]{Papaioannou:2021} proves the expression
\begin{equation}\label{IasonSAclos}
	S_A^\text{clos}
	=
	\frac{1}{P_F(1-P_F)} \int_{0}^{\Vert \valpha_A \Vert^2} \varphi_2(-\beta,-\beta;\rho)\mathrm{d}\rho,
\end{equation}
where $\varphi_2$ denotes the pdf of the bivariate normal distribution in \eqref{phi2}.
The expression \eqref{IasonSAclos} follows from \eqref{mySAclos}; to see this, combine the result by Owen in \cite[(3.6)]{Owen:1956} with the definition of the bivariate normal copula.
\end{rem}

The concept of a \textit{copula} is well known in Statistics, going back to the work by Sklar \cite{Sklar:1959, Sklar:1973}.
A copula models the dependence between random variables.
In particular, it describes a functional relation between the joint probability distribution of random variables and their marginals. 
An introduction to copula theory can be found in the monograph by Nelsen \cite{Nelsen:2006}.

The expression for $S_A^\text{clos}$ in \eqref{mySAclos} is mathematically equivalent to the expression in \eqref{IasonSAclos}.
However, we found that \eqref{mySAclos} is more suitable for proving sharp bounds for $S_A^\text{clos}$, and for studying the asymptotics of $S_A^\text{clos}$ in the limit $P_F\rightarrow 0$.
In particular, we use bounds for the bivariate normal copula proved by Meyer \cite{Meyer:2009, Meyer:2013}.
Since the journal article \cite{Meyer:2013} is not available at our institution, we refer to the equation numbers in the arXiv version \cite{Meyer:2009}.
We remark that Meyer credits Willink \cite{Willink:2004} for some of the bounds in \cite{Meyer:2009, Meyer:2013}.

\section{Two-sided tight bounds for the sensitivity indices}\label{sec:bounds}

In this section we derive bounds for the sensitivity indices. To this end we recall in \Cref{sec:bound:copula} general bounds for the copula $C(s,s;\rho)$, before we apply these bounds to the index $S_A^\text{clos}$ in \Cref{sec:bound:relSI}.
Refined bounds are presented in \Cref{sec:bound:opt} and in \Cref{sec:ranking} we discuss the ranking of the random inputs based on the bounds.

Recall that we consider an affine linear LSF of the form
$G(\vu)=\beta-\valpha^\top \vu$, where $\valpha, \vu \in \mathbb{R}^d$, $\Vert \valpha \Vert=1$ and $\beta \in \mathbb{R}$.
Without loss of generality we assume that $\alpha_j \neq 0$ for all $j=1,\dots,d$.
That is, all random variables $U_1,\dots,U_d$ are present in $G(\vU)$.

Our goal is to prove tight bounds for $S_A^\text{clos}+P_F$ and $1-S_A^t+P_F$.
We call a pair $(\ell, u) \in \mathbb{R}^2$ of bounds for a quantity $Q \in \mathbb{R}$ \textit{tight} if it holds $\ell \leq Q \leq u$ and $\ell / u$ is a constant independent of $P_F$.
In particular, we study the behavior of the reliability-oriented sensitivity indices $S_A^\text{clos}$ and $S_A^t$ for small values of the probability of failure $P_F$.
It has been observed empirically in \cite{Papaioannou:2021, Perrin:2019} that $S_j \rightarrow 0$ and $S_j^t \rightarrow 1$ as $P_F \rightarrow 0$. 
The heuristic explanation given in \cite{Papaioannou:2021, Perrin:2019} is that for very small failure probabilities $P_F \ll 1$  the failure events are triggered by specific realizations of the random input parameters which are influenced by all random variables $U_j$, $d=1,\dots,d$. 
For this reason the individual effects $S_j$ tend to zero and the total effects $S_j^t$ tend to one. 
In the following we show a stronger result:
We rigorously prove that all closed reliability-based Sobol' indices of an affine-linear LSF satisfy
\[
S_A^\text{clos} + P_F \sim \Phi(-\beta \cdot \gamma_A),
\]
where $\gamma_A^2=(1-\Vert \valpha_A \Vert^2)/(1+\Vert \valpha_A \Vert^2)$, $A \in \Pd$.
Moreover, we prove that all total effect reliability-based Sobol' indices of an affine-linear LSF satisfy
\[
1-S_A^t+P_F \sim \Phi(-\beta \cdot \gamma_{A^c}).
\]

\subsection{Bounding the bivariate normal copula}\label{sec:bound:copula}

The following results have been proved by Meyer \cite[Theorem~5.1]{Meyer:2009} with reference to work by Steck and Owen \cite{Steck:1962}.

\begin{prop}{\cite[eq.(A)]{Steck:1962}}
	Let $\rho \in (-1,1)$ and define the function
	\begin{equation}\label{g}
		g(s;\rho)
		:=
		\Phi\left(\sqrt{\frac{1-\rho}{1+\rho}} \Phi^{-1}(s)\right), \quad s \in [0,1].
	\end{equation}
	Then it holds
	\begin{equation}\label{Css_rho}
		C(s,s;\rho)
		=
		2 \int_0^s g(z;\rho)\mathrm{d}z.
	\end{equation}
\end{prop}

\begin{prop}[{\cite[Theorem~5.1]{Meyer:2009}}]\label{prop:bound_copula}
	Let $C(\cdot,\cdot;\rho)$ denote the bivariate normal copula in \eqref{copula}, where $\rho \in [0,1)$.
	Then it holds
	\begin{equation}\label{eq:bound_copula}
		s \cdot g(s;\rho) \leq C(s,s;\rho) \leq 2 s \cdot g(s;\rho), \quad s\in [0,1/2].
	\end{equation}
\end{prop}

\subsection{Bounding the reliability-based Sobol' indices}\label{sec:bound:relSI}

Now we formulate the main result of this section.

\begin{thm}[Two-sided bounds for $S_A^\text{clos}$; affine linear limit-state function]\label{thm:bound_SAclos}
	Consider an affine linear limit-state function of the form $G(\vu)=\beta-\valpha^\top \vu$, $\valpha, \vu \in \mathbb{R}^d$, $\Vert \valpha \Vert=1$, $\beta \in \mathbb{R}$.
	Let $\beta \geq 0$.
	Let $\alpha_j \neq 0$ for all $j=1,\dots,d$.
	Define
	\begin{equation}\label{gammaA}
		\gamma_A:= \sqrt{\frac{1-\Vert \valpha_A \Vert^2}{1+\Vert \valpha_A \Vert^2}}, \quad A \in \Pd.
	\end{equation}
	Then it holds
	\begin{equation}\label{bound_SAclos}
		\frac{\Phi(-\beta \cdot \gamma_A)-P_F}{1-P_F} 
		\leq 
		S_A^\text{clos} 
		\leq
		\frac{2\Phi(-\beta \cdot \gamma_A)-P_F}{1-P_F}, \quad  A \in \Pd. 
	\end{equation}
\end{thm}	

\begin{proof}
	First, consider the case $\Vert \valpha_A\Vert \in [0,1)$.
	Then the bound in \eqref{bound_SAclos} follows by combining the expression for $S_A^\text{clos}$ in \eqref{mySAclos} and the copula bound in \eqref{eq:bound_copula}.
	Note that for $\beta\geq 0$ we have $s=P_F=\Phi(-\beta)\leq 1/2$. 
	Moreover, the correlation parameter is $\rho=\Vert \valpha_A \Vert^2\in [0,1)$.
	Next, consider the case $\Vert \valpha_A\Vert=1$. 
	The case $\rho=\Vert \valpha_A \Vert^2=1$ is excluded in the copula bound \eqref{eq:bound_copula}. 
	However, it is easy to see that the bounds in \eqref{bound_SAclos} hold true without invoking the copula bound.
	Indeed, for $\Vert \valpha_A\Vert=1$ we have $\gamma_A=0$, $\Phi(-\beta \cdot \gamma_A)=\Phi(0)=1/2$ and $S_A^{clos}=1$.
	The proof is complete.
\end{proof}

By relaxing the two-sided bounds in \eqref{bound_SAclos} we can show that $S_A^\text{clos}+P_F \sim \Phi(-\beta \cdot \gamma_A)$ for any $A \in \Pd$.

\begin{cor}\label{cor:asymptotics SAclos}
	Under the assumptions of Theorem~\ref{thm:bound_SAclos} it holds
	\begin{equation}\label{eq:bound SAclos}
		\Phi(-\beta \cdot \gamma_A) \leq S_A^\text{clos} + P_F \leq 4 \cdot \Phi(-\beta \cdot \gamma_A), \quad  A \in \Pd, 
	\end{equation}
	where $\gamma_A$ is defined in \eqref{gammaA}.
\end{cor} 

\begin{proof}
	From $0\leq P_F\leq 1/2$ we obtain $1 \leq 1/(1-P_F) \leq 2$.
	Combining these estimates and \eqref{bound_SAclos} shows the claim.
\end{proof}

The bounds for the total effect Sobol' indices follow analogously to the proof of Theorem~\ref{thm:bound_SAclos} by using the relation $S_A^t = 1-S_{A^c}^\text{clos}$. 
In addition, we show that $1-S_A^t+P_F \sim \Phi(-\beta \cdot \gamma_{A^c})$ for any $A \in \Pd$.

\begin{cor}[Two-sided bounds for $S_A^t$; affine linear limit-state function]\label{cor:asymptotics SAt}
	Under the assumptions of Theorem~\ref{thm:bound_SAclos} it holds
	\begin{equation}\label{bound_SAt}
		\frac{\Phi(-\beta \cdot \gamma_{A^c})-P_F}{1-P_F} 
		\leq 
		1-S_A^t 
		\leq
		\frac{2\Phi(-\beta \cdot \gamma_{A^c})-P_F}{1-P_F}, \quad  A \in \Pd, 
	\end{equation}
	and
	\begin{equation}\label{eq:bound SAt}
		\Phi(-\beta \cdot \gamma_{A^c}) \leq 1-S_A^t + P_F\leq 4 \cdot \Phi(-\beta \cdot \gamma_{A^c}), \quad  A \in \Pd, 
	\end{equation}
	where $\gamma_{A^c}$ is defined analogously to $\gamma_A$ in \eqref{gammaA}.
\end{cor}

In summary we have the following bounds for the closed Sobol' indices for affine linear LSFs,
\begin{equation}
S_A^\text{clos} + P_F
\sim 
\Phi(-\beta \cdot \gamma_A), \quad A \in \Pd.
\end{equation}
This includes the main effect Sobol' index $S_j$, where $A=\{j\}$.
For the total effect Sobol' indices for affine linear LSFs we have
\begin{equation}
1-S_A^t+P_F
\sim 
\Phi(-\beta \cdot \gamma_{A^c}),  \quad A \in \Pd.
\end{equation}

\subsection{Optimal bounds}\label{sec:bound:opt}
The copula bounds in Proposition~\ref{prop:bound_copula} are sufficient to prove the limiting behavior of the closed and total effect reliability indices $S_A^\text{clos}$ and $S_A^t$ for $P_F \rightarrow 0$, respectively.
However, the lower bound in \eqref{eq:bound_copula} is not sharp for a correlation coefficient $\rho$ close to one. 
Inspection of the proof reveals the reason: The lower bound is proved by a simple numerical quadrature argument for the concave, increasing function $g$ on $[0,1/2]$ defined in \eqref{g}; the lower bound is derived by application of the trapezium rule. 
Now $g(0;\rho)=0$ so the lower left vertex of the trapezium is always the origin $(0,0)$ for all $\rho<1$.
However,  $g(s;\rho) \rightarrow 1/2$ as $\rho \rightarrow 1$ and $s\rightarrow 0+$.
Meyer \cite{Meyer:2009, Meyer:2013} points out this fact and derives sharper, -- in fact optimal, -- bounds of the form
\[
\ell \cdot s \cdot g(s,\rho) \leq C(s,s;\rho) \leq u \cdot s \cdot g(s;\rho), \quad \ell, u \in \mathbb{R},
\]
where the constants $\ell, u \in [1,2]$ are as large and as small as possible, respectively.

\begin{prop}[{\cite[Theorem~5.2]{Meyer:2009}}]\label{prop:bound_copula_sharper}
	Let $C(\cdot,\cdot;\rho)$ denote the bivariate normal copula in \eqref{copula}, where $\rho \in [0,1]$.
	Then it holds
	\begin{equation}\label{eq:bound_copula_sharper}
		(1+2/\pi \cdot \arcsin(\rho))\cdot s \cdot g(s;\rho) \leq C(s,s;\rho) \leq (1+\rho) \cdot s \cdot g(s;\rho), \quad s\in [0,1/2].
	\end{equation}
\end{prop}

\begin{cor}[Optimal two-sided bounds for $S_A^\text{clos}$ and $S_A^t$; affine linear limit-state function]\label{cor:bounds:sharper}
	Under the assumptions of Theorem~\ref{thm:bound_SAclos} it holds
	\begin{equation}\label{bound_SAclos:sharper}
		\frac{(1+2/\pi \cdot \arcsin(\rho_A))\cdot \Phi(-\beta \cdot \gamma_A)-P_F}{1-P_F} 
		\leq 
		S_A^\text{clos} 
		\leq
		\frac{(1+\rho_A)\cdot \Phi(-\beta \cdot \gamma_A)-P_F}{1-P_F}, \quad  A \in \Pd. 
	\end{equation}
	where $\gamma_A$ is defined in \eqref{gammaA}, and $\rho_A=\Vert \valpha_A \Vert^2$, $A \in \Pd$.
	Moreover,
	\begin{equation}\label{bound_SAt:sharper}
		\frac{(1+2/\pi \cdot \arcsin(\rho_{A^c}))\cdot\Phi(-\beta \cdot \gamma_{A^c})-P_F}{1-P_F} 
		\leq 
		1-S_A^t 
		\leq
		\frac{(1+\rho_{A^c})\cdot \Phi(-\beta \cdot \gamma_{A^c})-P_F}{1-P_F}, \quad  A \in \Pd, 
	\end{equation}
\end{cor} 

\subsection{Ranking of the random inputs}\label{sec:ranking}

Looking at the analytic expression in \eqref{IasonSAclos} it is clear that the closed Sobol' index $S_A^\text{clos}$ is a monotonically increasing function in $\rho_A:=\Vert \valpha_A\Vert^2$.
Hence an ordering of the closed Sobol' indices gives an ordering of the index sets $A \in \Pd$ which can be used to rank groups of the input variables $U_1,\dots, U_d$.
This has been observed already by Papaioannou and Straub \cite{Papaioannou:2021}.
We now go a step further and investigate the question if we can instead use the upper bounds in \eqref{bound_SAclos} and \eqref{bound_SAclos:sharper} for ranking the inputs.
This is beneficial, because it eliminates the need to calculate $S_A^\text{clos}$ by Monte Carlo sampling or numerical quadrature for ranking purposes.
Indeed, the bounds in \eqref{bound_SAclos} and \eqref{bound_SAclos:sharper} require only the coefficient vector $\valpha_A$ in the LSF.
If $G$ arises from the FORM approximation \cite{Rackwitz1978}, these coefficients are the so-called FORM $\alpha$-factors.

The function $\gamma_A(\rho_A)=\sqrt{(1-\rho_A)/(1+\rho_A)}$ has $\gamma_A'(\rho_A)<0$ for $0\leq \rho_A\leq 1$ and is thus monotonically decreasing in $\rho_A$.
On the other hand, the function $\Phi(-\beta \cdot x)$ is monotonically decreasing in $x$ for $\beta \geq 0$.
Hence $\Phi(-\beta \cdot \gamma_A(\rho_A))$ and thus the upper bound for $S_A^\text{clos}$ in \eqref{bound_SAclos} is monotonically increasing in $\rho_A=\Vert \valpha_A\Vert^2$.
We conclude that the upper bound in \eqref{bound_SAclos} induces the exact same ranking as $S_A^\text{clos}$.
A similar argument shows that the function $(1+\rho_A) \cdot \Phi(-\beta \cdot \gamma_A(\rho_A))$ is monotonically increasing in $\rho_A$.
Again, the upper bound in \eqref{bound_SAclos:sharper} induces the exact same ranking as $S_A^\text{clos}$.
In conclusion, we can use the upper bounds in \eqref{bound_SAclos} and \eqref{bound_SAclos:sharper} for ranking the inputs. 

\section{Asymptotics of the sensitivity indices }\label{sec:asymptotics}

In this section we study the reliability-based sensitivity indices in the limit $P_F \rightarrow 0$.
We first explain why this limiting behavior is not obvious in \Cref{sec:limit}.
Then we prove the main result in \Cref{sec:limit:proof:with:bounds} using the copula bounds in \Cref{sec:bounds}.
An alternative proof is presented in \Cref{sec:limit:bounds:with:LHopital}.

\subsection{The indices in the limit of \texorpdfstring{$P_F\rightarrow 0$}{a zero failure probability}}\label{sec:limit}
We investigate the asymptotic behavior of the Sobol' indices of the failure indicator random variable $\mathbbm{1}_F(\vU)$ in the limit of a vanishing failure probability. 
Our starting point is the variance decomposition of the failure indicator random variable,
\begin{equation}\label{var1F}
\var \mathbbm{1}_F(\vU) 
= 
\sum_{A \in \Pd} \var \mathbbm{1}_{F,A}(\vU_A).
\end{equation}
The term on the left-hand side of the equality sign satisfies $\var \mathbbm{1}_F(\vU)=P_F(1-P_F) \rightarrow 0$ as $P_F\rightarrow 0$.
Now, the term on the right-hand side in \eqref{var1F} is a sum of finitely many non-negative terms.
Hence all the terms on the right-hand side of the equality sign in \eqref{var1F} must necessarily vanish in the limit $P_F \rightarrow 0$.
However, in the relative variance decomposition
\begin{equation}\label{relvar1F}
1
	= 
	\sum_{A \in \Pd} \frac{\var \mathbbm{1}_{F,A}(\vU_A)}{\var \mathbbm{1}_{F}(\vU)},
\end{equation}
in the limit $P_F \rightarrow 0$ this gives terms of the form $0/0$ which are undetermined.
Indeed,
\begin{equation}\label{limit_of_SA}
\lim_{P_F \rightarrow 0} S_A
=
\lim_{P_F \rightarrow 0} \frac{\var \mathbbm{1}_{F,A}(\vU_A)}{\var \mathbbm{1}_{F}(\vU)}
= \frac{0}{0}, \quad A \in \Pd.
\end{equation}
Hence a more precise analysis is needed to determine the asymptotics of the reliability-based sensitivity indices.

\subsection{Using the copula bounds}\label{sec:limit:proof:with:bounds}

In the remainder of this section we consider an affine linear LSF of the form $G(\vu)=\beta-\valpha^\top \vu$, where $\valpha, \vu \in \mathbb{R}^d$, $\Vert \valpha \Vert=1$ and $\beta \in \mathbb{R}$, $\beta\geq 0$.
Recall that  $P_F=\Phi(-\beta)$.
Without loss of generality we assume that $\alpha_j \neq 0$ for all $j=1,\dots,d$.
That is, all random variables $U_1,\dots,U_d$ are present in $G(\vU)$.
Our analysis for this case reveals an interesting 0-1 pattern of the Sobol' indices. 
Moreover, it follows that the relative variance decomposition of $\mathbbm{1}_F(\vU)$ in \eqref{relvar1F} collapses to a single non-zero term in the limit of $P_F \rightarrow 0$.
The two-sided bounds for the Sobol' indices in \Cref{sec:bounds} allow us to determine the limiting behaviour of the relative variances $S_A$ in \eqref{limit_of_SA} precisely.
We begin by proving rigorously that in the limit $P_F \rightarrow 0$ the closed and total Sobol' indices converge to either zero or one.

\begin{cor}[Limit of $S_A^\text{clos}$ and $S_A^t$ for $P_F \rightarrow 0$; affine linear limit-state function]\label{cor:limit SI}
	Let $A' =\{1,2,\dots,d\}$ and $A \in \Pd$.
	Then under the assumptions of Theorem~\ref{thm:bound_SAclos} it holds
	\begin{equation}\label{eq3}
		\lim_{P_F \rightarrow 0} S_A^\text{clos} 
		= 
		\begin{cases} 
			0, &\quad A \neq A',\\
			1, &\quad A=A',
		\end{cases}
	\end{equation}
	and
	\begin{equation}\label{eq4}
		\lim_{P_F \rightarrow 0} S_A^t 
		= 
		\begin{cases} 
			1, & \quad A \neq \emptyset,\\
		    0, & \quad A=\emptyset.
		\end{cases}	
	\end{equation}
\end{cor}

\begin{proof}
	For $A\neq A'$ it holds $\Vert \valpha_A \Vert \neq 1$ and $\gamma_A^2=(1-\Vert \valpha_A \Vert^2)/(1+\Vert \valpha_A \Vert^2) \neq 0$.
	Moreover, $\gamma_A$ does not depend on the reliability index $\beta$ and hence does not depend on the probability of failure $P_F$.
	From this it follows
	\[
	\lim_{P_F \rightarrow 0} \Phi(-\beta \cdot \gamma_A)
	=
	\lim_{\beta \rightarrow +\infty} \Phi(-\beta \cdot \gamma_A)
	=
	0.
	\]
	Together with \eqref{eq:bound SAclos} this shows the first claim in \eqref{eq3}.
	For $A=A'$ it holds $S_A^{clos}=1$.
	This shows the second claim in \eqref{eq3}.
	Analogously, the assumption $A \neq \emptyset$ gives $\Vert \valpha_A \Vert \neq 0$ and $\Vert \valpha_{A^c} \Vert=\sqrt{1-\Vert \valpha_A\Vert^2} \neq 1$; thus $\gamma_{A^c}\neq 0$.
	Hence
	\[
	\lim_{P_F \rightarrow 0} \Phi(-\beta \cdot \gamma_{A^c})
	=
	\lim_{\beta \rightarrow +\infty} \Phi(-\beta \cdot \gamma_{A^c})
	=
	0.
	\]
	Together with \eqref{eq:bound SAt} this shows the first claim in \eqref{eq4}.
	For $A=\emptyset$ it holds  $S_A^{t}=1-S_{A'}^{clos}=1-1=0$.
	This shows the second claim in \eqref{eq4}.
\end{proof}

	The results in Corollary~\ref{cor:limit SI} show rigorously that the closed and total effect Sobol' indices carry limited information for the reliability-based sensitivity analysis of affine-linear limit-state functions in the case of very small failure probabilities $P_F \ll 1$.
	Indeed, these indices are asymptotically either close to zero or close to one.
	This makes it challenging to estimate these indices by Monte Carlo sampling since a large number of samples is required for an accurate estimation.
	
	In fact, we can show more: In the limit $P_F \rightarrow 0$ the relative variance decomposition of the failure indicator random variable $\mathbbm{1}_F$ collapses to a single non-zero term which involves the interactions of all random variables $U_j$ with $\alpha_j\neq 0$, $j=1,\dots,d$.
	This formalizes a heuristic observation in \cite{Papaioannou:2021, Perrin:2019}.

\begin{cor}[Limit of relative variances for $P_F \rightarrow 0$; affine linear limit-state function]\label{cor:limit vardecomp}
Let $A' =\{1,2,\dots,d\}$ and $A \in \Pd$.
Consider the relative variance $S_A$ in \eqref{SA}.
Then, under the assumptions of Theorem~\ref{thm:bound_SAclos} it holds
\begin{eqnarray}
	\lim_{P_F \rightarrow 0} S_A &=& 0, \quad A \neq A',\label{eq1}\\
	\lim_{P_F \rightarrow 0} S_{A'} &=& 1.\label{eq2}
\end{eqnarray}
\end{cor}

\begin{proof}	
Recall that $S_A=V_A/V$, where $V_A=\var{\mathbbm{1}_{F,A}}{\vU_A}$ in \eqref{vardecomp} and $V=\var \mathbbm{1}_F$.
The representation in \cite[p.52]{SA_book},
\[
V_A 
=
\sum_{B\subseteq A} (-1)^{|A|-|B|} \var \cev{\mathbbm{1}_F}{\vU_B},
\]
gives
\[
S_A 
=
\sum_{B\subseteq A} (-1)^{|A|-|B|} S_B^{clos}.
\]
Together with Corollary~\ref{cor:limit SI} this proves \eqref{eq1}.
Note that for $A\neq A'$ we have $\Vert \valpha_A \Vert\neq 1$ and the limit in \eqref{eq3} applies.
The claim \eqref{eq2} follows from $\underset{P_F\rightarrow 0}{\lim}S_{A'}=\underset{P_F\rightarrow 0}{\lim}S_{A'}^{clos}=1$.
\end{proof}

\subsection{Using the copula derivative}\label{sec:limit:bounds:with:LHopital}

In this section we give an alternative proof of \eqref{eq3} in Corollary~\ref{cor:limit SI}.
The proof is more direct in the sense that we use the copula derivatives, and not the copula bounds in \Cref{sec:bounds}.
The proof idea might be useful to treat general, non-affine limit-state functions.

Recall from \eqref{mySAclos} that it holds
\[
	S_A^\text{clos}(P_F) 
	=
	\frac{C(P_F, P_F;\Vert \valpha_A \Vert^2)-P_F^2}{P_F(1-P_F)}
	=
	\frac{\Phi_2(\Phi^{-1}(P_F), \Phi^{-1}(P_F);\Vert \valpha_A \Vert^2)-P_F^2}{P_F(1-P_F)}.
\]
Observing that $S_A^\text{clos} $ is a smooth function of the probability of failure $P_F$, we can use L'Hôpital's rule to calculate the limit of $S_A^\text{clos}(P_F)$ as $P_F \rightarrow 0$.
We obtain
\[
\begin{split}
	\lim_{P_F \rightarrow 0}
	S_A^\text{clos}(P_F)
	&=
	\lim_{P_F \rightarrow 0}
	\frac{\Phi_2(\Phi^{-1}(P_F), \Phi^{-1}(P_F);\Vert \valpha_A \Vert^2)-P_F^2}{P_F(1-P_F)}\\
	&=
	\lim_{P_F \rightarrow 0}
	\frac{\frac{d}{d P_F}\Phi_2(\Phi^{-1}(P_F), \Phi^{-1}(P_F);\Vert \valpha_A \Vert^2)-2P_F}{1-2P_F}.
\end{split}
\]
It remains to calculate the derivative of the bivariate normal cdf.
Let $\rho \in (-1,1)$. 
Then it holds
\[
\partial_x \Phi_2(x,y;\rho)
=
\varphi(x) \Phi\left(\frac{y-\rho x}{\sqrt{1-\rho^2}}\right)
\]
and
\[
\partial_y \Phi_2(x,y;\rho)
=
\varphi(y) \Phi\left(\frac{x-\rho y}{\sqrt{1-\rho^2}}\right).
\]
Thus, for $P_F \neq 0$ we arrive at
\[
\begin{split}
	\frac{d}{d P_F}\Phi_2(\Phi^{-1}(P_F), \Phi^{-1}(P_F);\Vert \valpha_A \Vert^2)
	&=
	2\varphi(\Phi^{-1}(P_F)) \Phi\left(\frac{\Phi^{-1}(P_F)(1-\Vert \valpha_A\Vert^2)}{\sqrt{1-\Vert \valpha_A\Vert^4}}\right)\frac{d}{d P_F}\Phi^{-1}(P_F)\\
	&=
	2\varphi(\Phi^{-1}(P_F)) \Phi\left(\frac{\Phi^{-1}(P_F)(1-\Vert \valpha_A\Vert^2)}{\sqrt{1-\Vert \valpha_A\Vert^4}}\right)\frac{1}{\varphi(-\beta)}\\
	&=
	2 \Phi\left(\frac{\Phi^{-1}(P_F)(1-\Vert \valpha_A\Vert^2)}{\sqrt{1-\Vert \valpha_A\Vert^4}}\right).
\end{split}
\]
Let $A':=\{1,2,\dots,d\}$.
We distinguish the following cases:
\begin{enumerate}
	\item
	$A\neq A'$ which implies 	$\Vert \valpha_A \Vert \neq 1$.
	In this case it holds $1-\Vert \valpha_A \Vert^2\neq 0$ and $\sqrt{1-\Vert \valpha_A\Vert^4} \neq 0$.
	Thus,
	\[
	\lim_{P_F \rightarrow 0} 2 \Phi\left(\frac{\Phi^{-1}(P_F)(1-\Vert \valpha_A\Vert^2)}{\sqrt{1-\Vert \valpha_A\Vert^4}}\right)
	= 0
	\]
	and
	\[
	\lim_{P_F \rightarrow 0}
	S_A^\text{clos}
	=
	\frac{0-0}{1-0}
	=0.
	\]
	\item 
	$A= A'$, which implies $\Vert \valpha_A \Vert = 1$.
	In this case, it is easy to see that $S_A^\text{clos}=1$ independently of $P_F$.
	Thus, 
	\[
	\lim_{P_F \rightarrow 0}
	S_A^\text{clos}
	=1.
	\]
\end{enumerate}
This finishes the alternative proof based on copula derivatives.

\section{Numerical experiments}\label{sec:exa}

In this section we illustrate our theoretical results.
In the first example we consider an affine linear LSF. 
Here we study the tightness of the two-sided bounds in \Cref{sec:bounds} for the reliability-oriented Sobol' indices.
In the second example we consider a nonlinear LSF associated with a steel column problem, and study the bounds in \Cref{sec:bounds} for the FORM approximation \cite{Rackwitz1978} of the LSF.
The numerical results have been obtained with the MATLAB version 24.2.0.2740171 (R2024b) Update 1.

\subsection{Analytic affine linear limit-state function}\label{exa:linear}

In this problem we have $d=2$ random inputs and the affine linear limit-state function $G(\vu)=\beta-\valpha^\top \vu$, $\Vert \valpha\Vert=1$, $\beta \geq 0$.
We vary $\alpha_1$, thus varying the relative importance of the first input $u_1$ compared the second input $u_2$.
We consider three cases: $\alpha_1=0.1$, $\alpha_1=0.5$, and $\alpha_1=0.9$.
For the closed Sobol' index $S_A^\text{clos}$ and the total Sobol' index $S_A^t$ we assess the optimal bounds in Corollary~\ref{cor:bounds:sharper}.

\begin{figure}[ht]
	\includegraphics[width=0.5\textwidth]{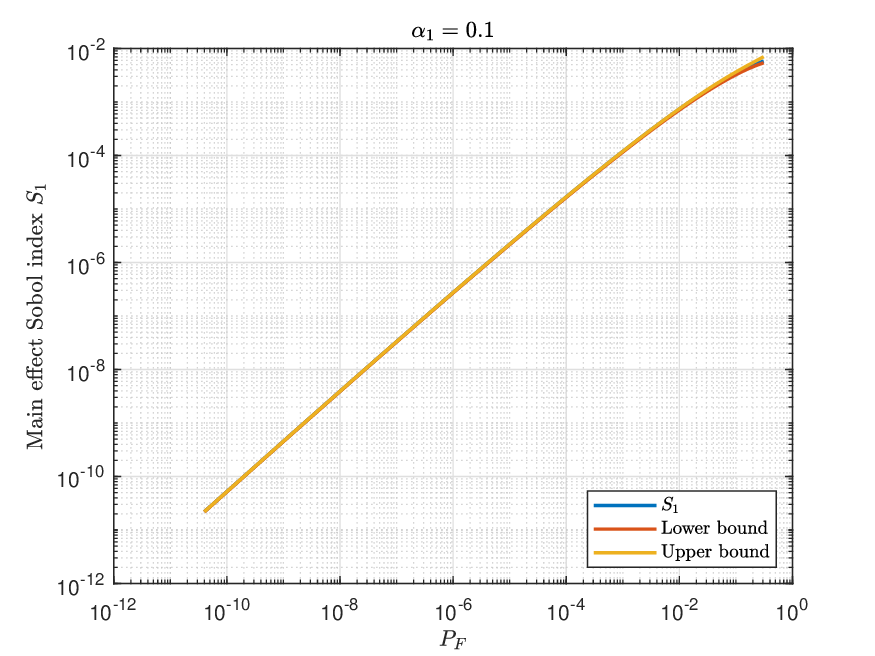}
	\includegraphics[width=0.5\textwidth]{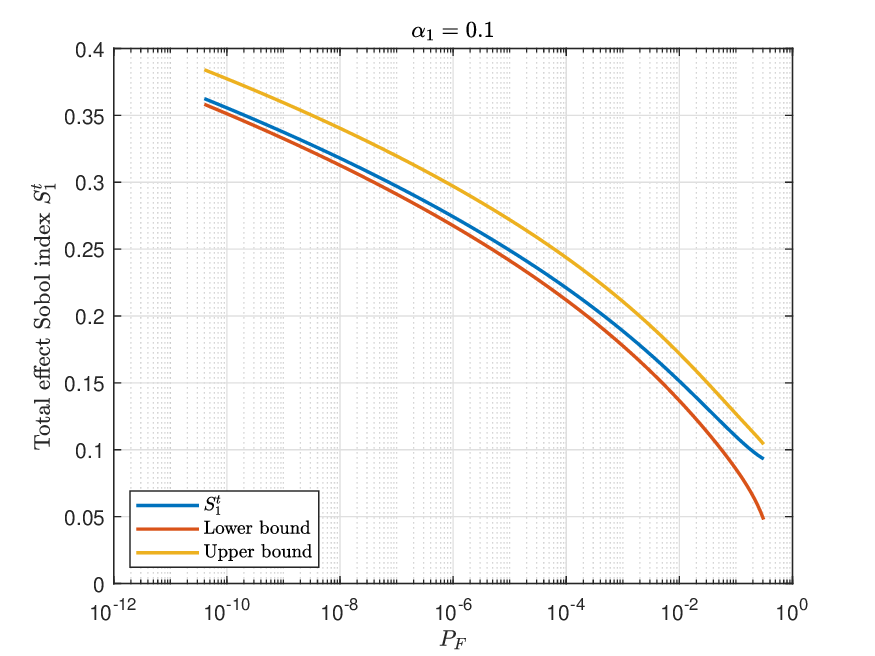}
	
	\caption{Bounds for main effect (left panel) and total effect (right panel) for affine linear limit-state function in Example~\ref{exa:linear} with coefficient $\alpha_1=0.1$. }\label{fig:alpha=01}
\end{figure}

\begin{figure}[ht]
	\includegraphics[width=0.5\textwidth]{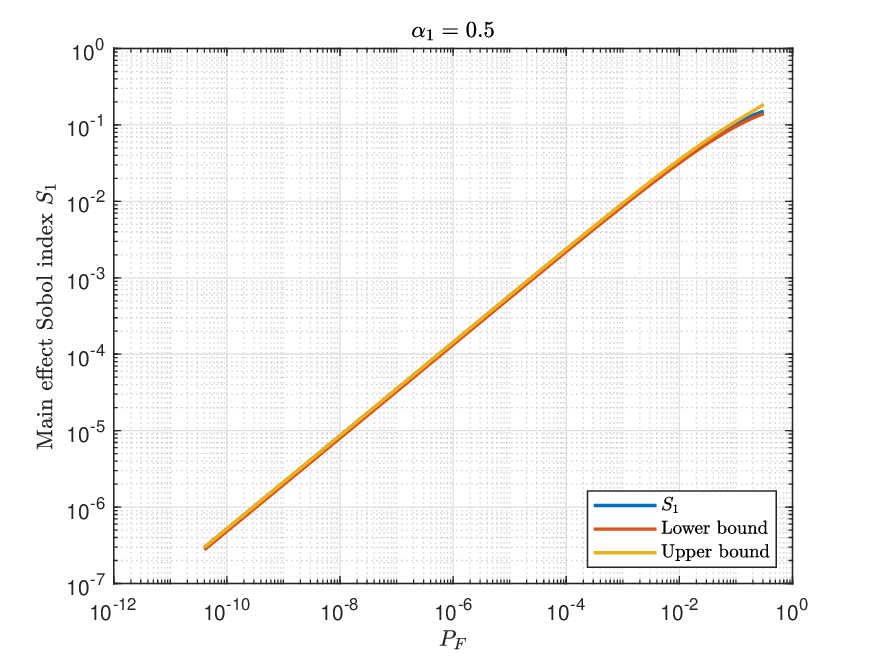}
	\includegraphics[width=0.5\textwidth]{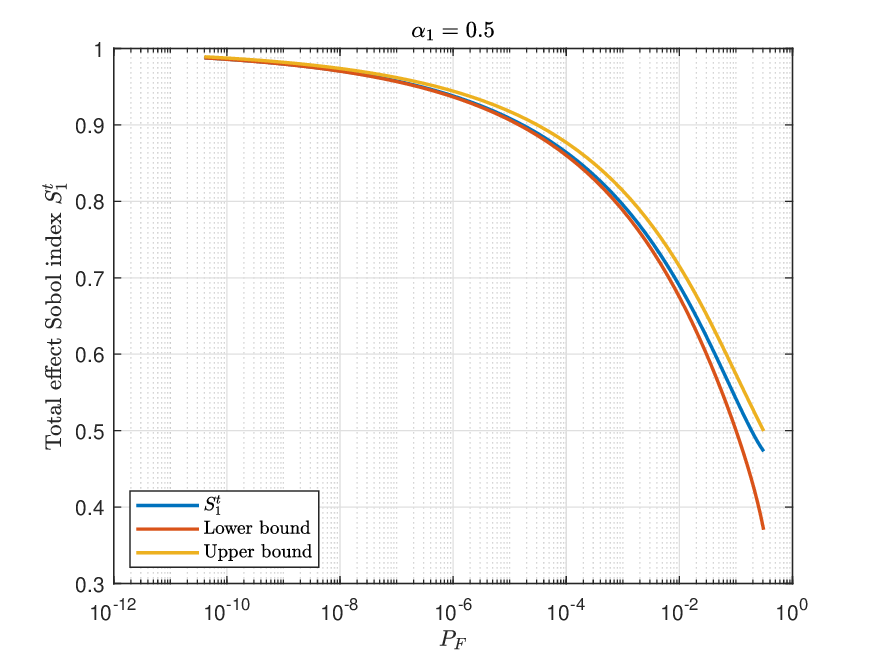}
	
	\caption{Bounds for main effect (left panel) and total effect (right panel) for affine linear limit-state function in Example~\ref{exa:linear} with coefficient $\alpha_1=0.5$. }\label{fig:alpha=05}
\end{figure}

\begin{figure}[ht]
	\includegraphics[width=0.5\textwidth]{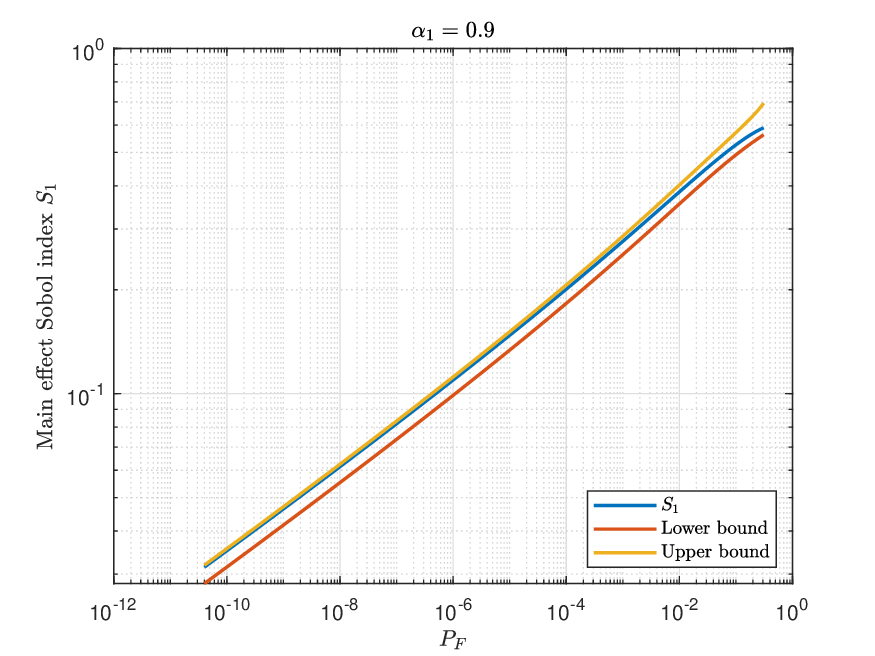}
	\includegraphics[width=0.5\textwidth]{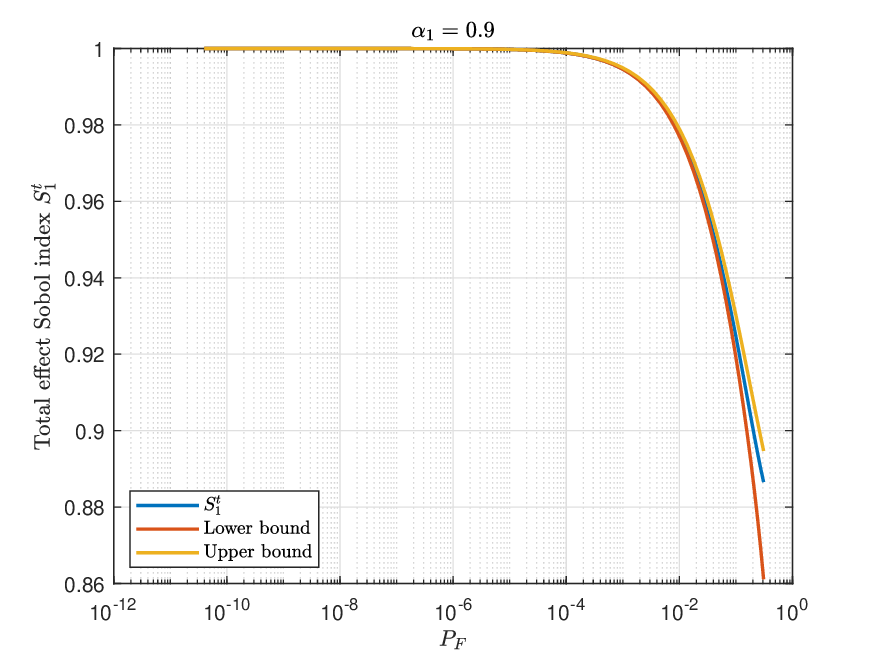}
	
	\caption{Bounds for main effect (left panel) and total effect (right panel) for affine linear limit-state function in Example~\ref{exa:linear} with coefficient $\alpha_1=0.9$. }\label{fig:alpha=09}
\end{figure}

In the left panel in Figures~\ref{fig:alpha=01}--\ref{fig:alpha=09} we see the main effect Sobol' index $S_1$ together with the lower and upper bounds for different values of the failure probability $P_F$ and varying coefficient $\alpha_1$.
It is clearly visible in these figures that the optimal lower and upper bounds in Corollary~\ref{cor:bounds:sharper} are tight in all three cases for $\alpha_1$.
It is also clearly visible that the main effect index $S_1$ decreases as the failure probability $P_F$ decreases and that $S_1$ becomes small for small values of $P_F$, although the absolute value of $S_1$ depends of course on the relative importance of $U_1$ compared to $U_2$ as expressed by the value of $\alpha_1$.
This is consistent with the theoretical results in \Cref{sec:bounds}.

Next we study the bounds for the total effect index $S_1^t$.
In the right panel in Figures~\ref{fig:alpha=01}--\ref{fig:alpha=09} we see the total effect Sobol' index $S_1^t$ together with the lower and upper bounds for different values of the failure probability $P_F$ and varying coefficient $\alpha_1$.
It is again clearly visible in these figures that the optimal lower and upper bounds in Corollary~\ref{cor:bounds:sharper} are tight in all three cases for $\alpha_1$.
It is also clearly visible that the total effect $S_1^t$ increases as the failure probability $P_F$ decreases.
This is again consistent with the theoretical results in \Cref{sec:bounds}.

\subsection{Steel column}\label{exa:steel}

This is a classical test problem in reliability sensitivity analysis with a \textit{nonlinear} LSF \cite{Papaioannou:2019, Papaioannou:2021}. 
Although our bounds in \Cref{sec:bounds} do not apply for nonlinear LSFs, we demonstrate that our bounds are sharp for the sensitivity indices associated with the FORM approximation \cite{Rackwitz1978} of the LSF, that is the Taylor expansion of $G$ anchored at the design point and truncated after the linear terms.
The LSF associated with the steel column reads
\[
G(\vU)
=
1-\left(\frac{P}{f_y A_s}+\frac{P \delta_0}{f_y W_s}\cdot \frac{P_b}{P_b-P}\right),
\]
where $\vU:=(P_p, P_e, \delta_0, f_y, E)^\top$ is the random input vector.
The components of $\vU$ are statistically independent. 
The distribution of each component is given in Table~\ref{tab:stoch_param_steel_column}.
The compressive load $P=P_p+P_e$ has two components, the permanent load $P_p$ and the environmental load $P_e$.
The Euler buckling load is
\[
P_b=\frac{\pi^2 E I_s}{L^2}.
\]
The deterministic model parameters are summarized in Table~\ref{tab:det_param_steel_column}.
The dimensions of the steel column are $L=7.5$ [m], $b=h=250$ [mm], $t_b=15$ [mm] and $t_h=10$ [mm]. 

\begin{figure}[ht]
	\includegraphics[width=0.5\textwidth]{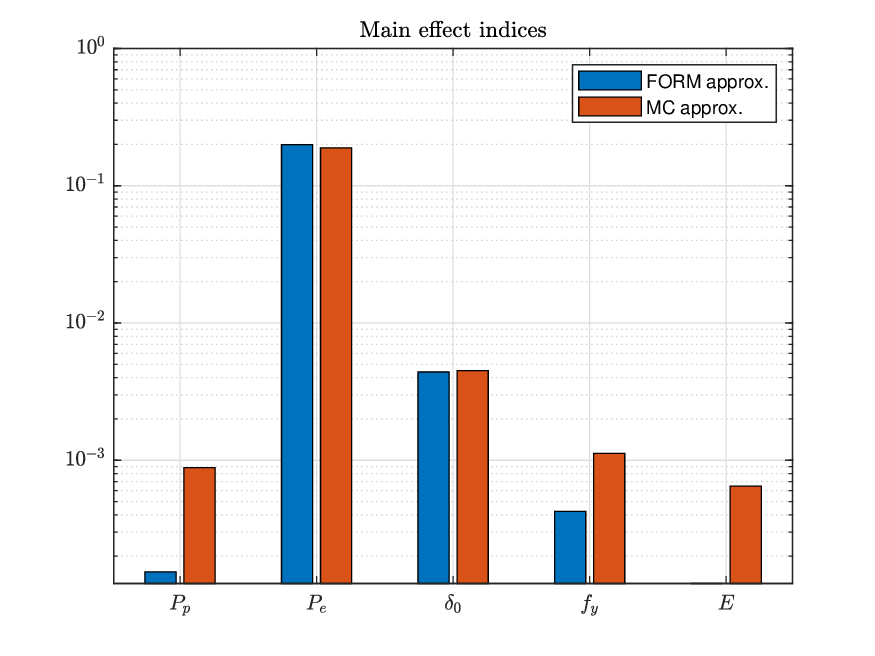}
	\includegraphics[width=0.5\textwidth]{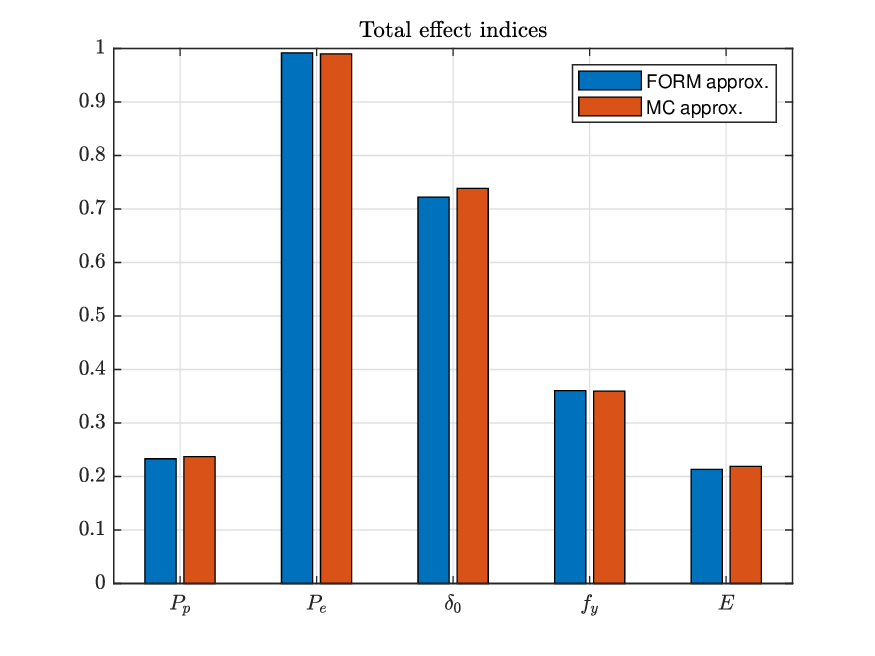}
	
	\caption{The main effect (left panel) and total effect (right panel) reliability sensitivity indices for the steel column problem in Example~\ref{exa:steel}. We compare the FORM approximation and the Monte Carlo approximation of the Sobol' indices.}\label{fig:steel:FORM vs MC}
\end{figure}

As first step we reproduce the numerical results in \cite[Section~5.1]{Papaioannou:2021}.
We compare the FORM approximation computed by numerical integration with the function \texttt{integral} in MATLAB and the Monte Carlo approximation of the reliability-based Sobol' indices computed by a pick-freeze estimator \cite{Sobol:1993} with $N=10^7$ samples.
The results in Figure~\ref{fig:steel:FORM vs MC} are consistent with the results in \cite[Section~5.1]{Papaioannou:2021}.
Note the logarithmic scaling of the vertical axis in the left panel.
Figure~\ref{fig:steel:FORM vs MC} reveals that the FORM approximation is inaccurate for main effects smaller than $10^{-3}$ in this example. 
The question of the accuracy of the FORM approximation requires further work outside the scope of this research.

\begin{figure}[ht]
	\includegraphics[width=0.5\textwidth]{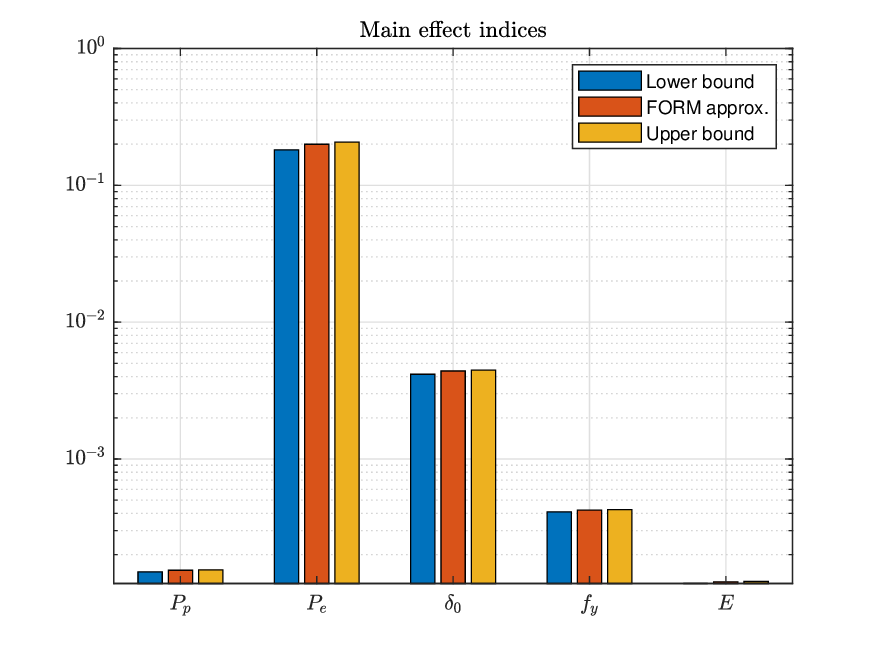}
	\includegraphics[width=0.5\textwidth]{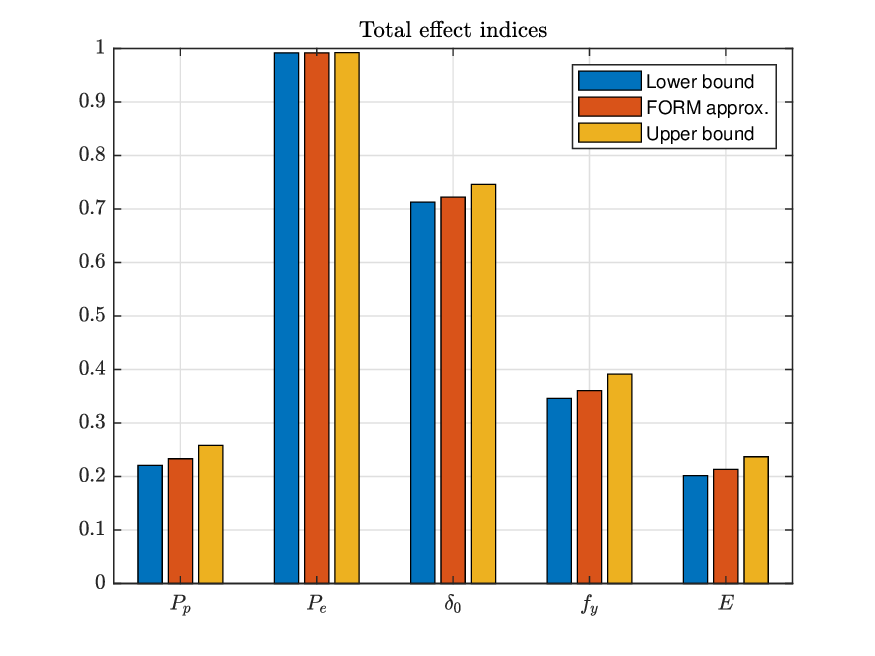}
	
	\caption{The FORM approximation of the main effect (left panel) and total effect (right panel) reliability sensitivity indices together with the lower and upper bounds in \eqref{bound_SAclos:sharper} and \eqref{bound_SAt:sharper} for the steel column problem in Example~\ref{exa:steel}. }\label{fig:steel:bounds}
\end{figure}

In Figure~\ref{fig:steel:bounds} we plot the FORM approximation of the main and total effect indices together with the lower and upper bounds in \eqref{bound_SAclos:sharper} and \eqref{bound_SAt:sharper}.
We see that the mathematical bounds for the main and total effects are tight.
Moreover, the upper bound for the main effect leads to the same ranking of the random inputs as the FORM approximation.
Indeed, the environmental load $P_e$ has the largest main effect, and the Young's modulus of the steel material $E$ has the smallest main effect.
These results are consistent with the theory in \Cref{sec:ranking}.

\begin{table}
	\begin{centering}
\begin{tabular}{llll}\hline
Parameter & Distribution & Mean value & Standard Dev.\\\hline
$P_p$ [kN] & Normal & 200 & 20\\
$P_e$ [kN] & Gumbel & 400 & 60\\
$\delta_0$ [mm] & Normal & 30 & 10\\
$f_y$ [MPa] & Log-normal & 400 & 32\\
$E$ [MPa] & Log-normal & $2.1 \times 10^5$ & $8.4 \times 10^3$	\\\hline
\end{tabular}
\caption{Steel column example: Distribution of random model parameters.}\label{tab:stoch_param_steel_column}
\end{centering}
\end{table}

\renewcommand{\arraystretch}{1.5}
\begin{table}
	\begin{centering}
		\begin{tabular}{ll}\hline
			Parameter & Definition\\\hline
			Area of cross section & $A_s=2bt_b+ht_h$\\
			Section modulus of cross section & $W_s=\frac{h t_h^3}{6b}+\frac{t_b b^2}{3}$\\
			Moment of inertia of the cross section & $I_s = \frac{h t_h^3}{12}+\frac{t_b b^3}{6}$\\\hline
		\end{tabular}
		\caption{Steel column example: Deterministic model parameters.}\label{tab:det_param_steel_column}
	\end{centering}
\end{table}
\renewcommand{\arraystretch}{1}

\section{Concluding remarks}\label{sec:conclusion}

In this work we analyzed the Sobol' sensitivity indices of indicator random variables associated with a failure event.
We proved tight two-sided bounds for the closed and total Sobol' indices for affine linear limit-state functions and standard Gaussian inputs.
The bounds can be used to rank the inputs, and the ranking is identical to the ranking induced by the closed Sobol' indices.
This eliminates the need to evaluate these Sobol' indices by Monte Carlo sampling or numerical quadrature for ranking purposes.
In addition we showed that for affine linear limit-state functions and standard Gaussian inputs the closed and total Sobol' indices converge to either zero or one in the limit of the failure probability going to zero.
This proves rigorously an empirical observation in previous studies.
Moreover, the result implies that for affine linear limit-state functions and standard Gaussian inputs the relative variance decomposition of the failure indicator random variable collapses to a single non-zero term, which involves the interactions of all random variables present in the limit-state function, in the limit of a vanishing failure probability.

This work can be extended to more general, non-affine LSFs. 
The key challenge is to find suitable copula bounds for the joint failure event in the numerator of the closed Sobol' index.
For non-affine LSFs these copulas are not based on Gaussian densities.
The asymptotic behavior of the sensitivity indices is also not easily foreseen and must be investigated separately for non-affine LSFs.
As a practical alternative, in ongoing work \cite{PTU:2026} we approximate the single and joint event failure probability in the reliability-based sensitivity indices by FORM and SORM, and study the asymptotics of the SORM approximation.

\paragraph{Acknowledgments.} 
The author thanks Iason Papaioannou for useful discussions and for providing the MATLAB implementation of the steel column problem.
This research did not receive any specific grant from funding agencies in the public, commercial, or not-for-profit sectors.

\printbibliography

\end{document}